\documentclass[11pt]{amsart}

\usepackage[margin=1.15in]{geometry}
\usepackage{amsmath,amssymb,mathtools}
\usepackage{microtype}
\usepackage{xcolor}
\usepackage[colorlinks=true,linkcolor=blue!55!black,citecolor=blue!55!black,urlcolor=blue!55!black]{hyperref}
\usepackage[nameinlink,noabbrev,capitalise]{cleveref}

\DeclarePairedDelimiter\norm{\lVert}{\rVert}
\DeclarePairedDelimiter\abs{\lvert}{\rvert}
\newcommand{\R}{\mathbb{R}}
\newcommand{\E}{\mathbb{E}}
\newcommand{\St}{\operatorname{St}}
\newcommand{\tr}{\operatorname{tr}}
\newcommand{\im}{\operatorname{im}}
\newcommand{\smin}{\sigma_{\min}}
\newcommand{\lmin}{\lambda_{\min}}
\newcommand{\Lip}{\operatorname{Lip}}
\newcommand{\coLip}{\operatorname{coLip}}
\newcommand{\eps}{\varepsilon}

\newtheorem{theorem}{Theorem}[section]
\newtheorem{proposition}[theorem]{Proposition}
\newtheorem{lemma}[theorem]{Lemma}
\newtheorem{corollary}[theorem]{Corollary}
\theoremstyle{definition}
\newtheorem{definition}[theorem]{Definition}
\theoremstyle{remark}
\newtheorem{remark}[theorem]{Remark}

\title{Bilipschitz polarization of orthogonal quotients}
\author{Connor Anderson}
\email{anderson.con@northeastern.edu}

\begin{document}

\begin{abstract}
  We prove a metric analogue of Weyl's polarization theorem for compact
  orthogonal group actions.  A bilipschitz embedding of the orbit space of
  sufficiently many copies of the representation induces one for any larger
  number of copies, with distortion overhead bounded independently of that
  number and tending to one as the starting number of copies grows.
  Consequently, the Euclidean distortions of these orbit spaces converge at an
  explicit rate as the number of copies grows.  As an application, we treat
  point clouds under the $2$-Wasserstein metric.
\end{abstract}

\maketitle

\section{Introduction and background}

Throughout, $V$ is a real inner-product space of dimension $n\geq1$ and $G\leq
\mathrm{O}(V)$ is a compact group acting orthogonally.  We write $\R[V]$ for the
polynomial functions on $V$ and $\R[V]^G$ for the subalgebra of $G$-invariant
polynomials.

\subsection{Invariant rings, Noether numbers, and polarization}
\label{subsec:invariants}

Classical invariant theory studies the orbit space $V/G$ through $\R[V]^G$.
For compact $G$, $\R[V]^G$ is a finitely generated $\R$-algebra: Hilbert
proved this for the special linear group acting on forms \cite{Hilbert1890},
and invariant integration extends his argument to compact groups
\cite{DerksenKemper2015}.  Define the \emph{Noether number}
\[
  \beta_G(V)
  =\min\{m:\ \R[V]^G\text{ is generated by invariants of degree}\leq m\}.
\]
For finite groups Noether's bound gives $\beta_G(V)\leq|G|$
\cite{Noether1916}.  Finitely many invariants of degree at most
$\beta_G(V)$ separate the orbits
of a compact group and so provide an algebraic model of $V/G$; separating
sets, and how they behave under polarization, are studied in
\cite{DraismaKemperWehlau2008,Domokos2007}.

For $k\geq1$ let $V^k=V\oplus\cdots\oplus V$ carry the diagonal action.
Fix $1\leq\ell\leq k$.
For $X=(v_1,\ldots,v_k)\in V^k$ and $A\in\R^{k\times\ell}$, write $XA\in
V^\ell$ for the tuple whose $a$th entry is $\sum_{j=1}^kA_{ja}v_j$; this is
matrix multiplication once $X$ is written as the $n\times k$ matrix with
columns $v_j$, as in \cref{sec:polarization}.  Right multiplication forms
linear combinations of the copies and commutes with the diagonal $G$-action.
Let $f\in\R[V^\ell]^G$ be a homogeneous invariant of total
degree $m$.  Introduce a $k\times\ell$ matrix $T=(t_{ja})$ of auxiliary
variables and expand
\[
  f(XT)=\sum_{\alpha} f_{\alpha}(X)\,t^{\alpha},
\]
where $\alpha$ runs over the exponent matrices in $\mathbb
Z_{\geq0}^{k\times\ell}$
whose entries sum to $m$, and $t^\alpha=\prod_{j,a}t_{ja}^{\alpha_{ja}}$.
The coefficient polynomials $f_{\alpha}$ are the \emph{polarizations of $f$
from $V^\ell$ to $V^k$}.  Each is $G$-invariant and homogeneous of total
degree $m$.  Their linear span equals the span of the polynomials
$X\mapsto f(XA)$ with $A\in\R^{k\times\ell}$, by polynomial interpolation in
the entries of $A$.  When $\ell=1$, this reduces to
expanding $f(t_1v_1+\cdots+t_kv_k)$.

Weyl's polarization theorem states that, for $k\geq n$, $\R[V^k]^G$
is generated by the
polarizations of $\R[V^n]^G$ \cite[Ch.~II, \S5, Theorem~(2.5.A),
p.~44]{Weyl1946}; polarization also produces
separating sets on many copies from separating sets on few copies
\cite[Theorem~2.4]{DraismaKemperWehlau2008}; see also
\cite{Domokos2007}.  Two facts will guide us.
First, restriction along the equivariant inclusion $V^k\subseteq V^{k+1}$ is a
surjection $\R[V^{k+1}]^G\to\R[V^k]^G$ that does not increase degrees, so
$\beta_G(V^k)$ is nondecreasing in $k$.  Second, since polarization preserves
total degree, $\beta_G(V^k)\leq\beta_G(V^n)$ for $k\geq n$.  Hence
\[
  \beta_G(V^k)=\beta_G(V^n)\qquad(k\geq n):
\]
\emph{the Noether number of the diagonal powers is eventually constant.}
Informally, the degrees needed to describe $V^k/G$ algebraically stop growing
once $k\geq n$, although the number of generators and the dimension of the
quotient continue to grow with $k$.

\subsection{Euclidean distortion of orbit spaces}

Because $G$ acts by isometries, $V/G$ carries the quotient metric
\[
  d_G([x],[y])=\min_{g\in G}\norm{x-gy},
  \qquad x,y\in V,
\]
where $[x]=Gx$ denotes the $G$-orbit of $x$; the minimum is attained because
$G$ is compact.  Algebraic coordinates are not designed to respect this
metric.  For the sign action of $\{\pm1\}$ on $\R$, every invariant polynomial
is a polynomial in $t^2$, so any polynomial invariant map $F$ satisfies
$\norm{F(t)-F(0)}=O(t^2)$, while $d_G([t],[0])=\abs t$; orbit separation by
itself therefore gives no quantitative lower Lipschitz estimate.
Bilipschitz invariant theory, formulated in \cite{CahillIversonMixon2024} and
developed in \cite{BlumSmithEtAl2025}, asks instead for invariant maps whose
Euclidean distances are comparable, in both directions, with $d_G$.

\begin{definition}\label[definition]{def:bilip}
  Let $E$ be a real Hilbert space and let $F:V\to E$ be $G$-invariant.  The map
  $F$ descends to $V/G$, and we call the descended map bilipschitz if there are
  constants $0<\alpha\leq\gamma$ such that
  \[
    \alpha d_G([x],[y])
    \leq \norm{F(x)-F(y)}
    \leq \gamma d_G([x],[y])
  \]
  for all $x,y\in V$.  For a map $T:(Y,d_Y)\to E$, write $\Lip(T)$
  and $\coLip(T)$
  for the supremum and infimum, respectively, of
  \[
    \frac{\norm{T(x)-T(y)}}{d_Y(x,y)}
  \]
  over distinct $x,y\in Y$.  When $\coLip(T)>0$, its distortion is
  $\kappa(T)=\Lip(T)/\coLip(T)$.
  For a $G$-invariant map, $\Lip$, $\coLip$, and $\kappa$ refer to its induced
  map on the metric quotient.
\end{definition}

These bounds give $\kappa(F)\leq\gamma/\alpha$.  For a
metric space $Y$, the \emph{Euclidean distortion} $c_2(Y)$ is the infimum of the
distortions of all bilipschitz maps from $Y$ into real Hilbert spaces.  For a
compact group $G$ the quotient $V/G$ has finite Euclidean distortion: the
compact-quotient theorem \cite[Proposition~36]{BlumSmithEtAl2025} gives this
for the quotient $S(V)/G$ of the unit sphere $S(V)\subseteq V$, and
homogeneous extension
\cite[\S4]{CahillIversonMixon2024} passes from $S(V)/G$ to $V/G$.
For finite groups $G\leq \mathrm{O}(d)$, max filtering with
Gaussian templates implies the bound
$c_2(\R^d/G)\leq4e^{3/2}\abs G^{5/2}\ln^{1/2}(e\abs G)$, independent
of $d$, by taking the infimum over finite template banks in
\cite[Theorem~32]{MixonQaddura2025}, whose distortion bounds approach this
constant as the number of templates grows.
Since this bound depends only on $\abs G$, applied to $V^k$ it already bounds
$c_2(V^k/G)$ uniformly in $k$ for a fixed finite group, and together with the
monotonicity $c_2(V^k/G)\leq c_2(V^{k+1}/G)$ under zero padding
\eqref{eq:padding} it gives convergence as $k\to\infty$.  For
infinite compact groups the general existence proof
\cite[Proposition~36]{BlumSmithEtAl2025}, which glues local embeddings, gives
little quantitative control in terms of the representation, although explicit
optimal coordinates are known in special cases, such as the standard actions
of $\mathrm{O}(r)$ and $\mathrm{U}(r)$ on several copies
\cite[Proposition~17, Remark~18]{BlumSmithEtAl2025}.  Absolute bounds
do not by themselves compare the
optimal distortion of $V^k/G$ with that of a quotient with fewer copies, which
is the question of this paper.

\subsection{Point clouds}\label{subsec:clouds}

A motivating example is the symmetric group $S_n$ acting on $n$-tuples of
points of $\R^d$ by permuting the points.  Writing an $n$-tuple as an
$n\times d$
matrix $X$ whose rows are the points, this is the diagonal action of $S_n$ on
$V^d$ with $V=\R^n$ the permutation representation, and the orbits are the
\emph{point clouds} of $n$ points in $\R^d$.  If $X$ has rows
$x_1,\ldots,x_n$ and $\nu_X=\frac1n\sum_i\delta_{x_i}$ denotes the empirical
measure of the cloud, then by Birkhoff's theorem there is an optimal coupling
between two uniform empirical measures that is induced by a permutation, so
\[
  d_{S_n}([X],[Y])=\min_{\sigma\in S_n}\norm{\sigma X-Y}
  =\sqrt n\,W_2(\nu_X,\nu_Y):
\]
up to the factor $\sqrt n$, the quotient distance is the $2$-Wasserstein
distance between the clouds \cite[Proposition~2.1]{PeyreCuturi2019}; see
also \cite{Villani2009}.  Bilipschitz invariants of this quotient are
Euclidean coordinates on point
clouds that quantitatively respect optimal-transport distance, as applications
to shape comparison and permutation-invariant learning require.  For $d=1$
sorting is an isometry and $c_2=1$; for two points in the plane, the
orthogonal change of variables
$(x_1,x_2)\mapsto\bigl((x_1+x_2)/\sqrt2,\;(x_1-x_2)/\sqrt2\bigr)$ turns the
transposition into the map fixing the first block and negating the second, so
the quotient is isometric to $\R^2\times\bigl(\R^2/\{\pm1\}\bigr)$.  The
factor $\R^2/\{\pm1\}$ has distortion $\sqrt2$
\cite[Corollary~36]{CahillIversonMixon2024}, and the distortion of such a
product is the maximum of the distortions of its factors
\cite[Lemma~39]{CahillIversonMixon2024}, so $c_2=\sqrt2$ for two points in the
plane.  For general $n$ and $d$,
sorting-based embeddings with distortion $O(n^2)$, independent of $d$, are
constructed in \cite[Theorem~14]{DymEtAl2025}.  Together with monotonicity in
$d$ (adjoin a zero coordinate), this already implies that the distortion
converges as $d\to\infty$ for fixed $n$.  In this example the number of
copies is the ambient dimension $d$, and the quantitative question of how the
distortion of $V^d/S_n$ compares with its value in a fixed lower dimension is
the metric analogue of the stabilization of Noether numbers.

\subsection{Overview}\label{subsec:overview}

For integers $\ell\geq r\geq1$, let $\Gamma_{\ell,r}$ be an $\ell\times r$
matrix with independent standard Gaussian entries, and let
\[
  a_{\ell,r}=\E\,\smin(\Gamma_{\ell,r})^2
\]
be its expected squared least singular value.
The main result uses this two-parameter family at $r=2n$:
\cref{thm:stab,cor:rate} give the comparison
\[
  c_2(V^\ell/G)\leq c_2(V^k/G)\leq
  c_2(V^\ell/G)\sqrt{\frac{\ell}{a_{\ell,2n}}}
  \leq\frac{c_2(V^\ell/G)}{1-\sqrt{2n/\ell}}
  \qquad(k\geq\ell\geq2n),
\]
the last inequality for $\ell>2n$; in particular $\lim_kc_2(V^k/G)\leq
2\,c_2(V^{8n}/G)$. The comparison transfers a distortion bound on \(V^\ell/G\)
to every larger diagonal power, uniformly in \(k\). This transfer of embeddings
is the metric analogue of polarization considered here.

\Cref{sec:polarization} constructs the lift, an $L^2$-valued map obtained by
compressing with Haar-random orthonormal frames, with lower constant governed
by the principal angles between a fixed $2n$-plane and a Haar-random
$\ell$-plane, and compares it with the least singular values of Gaussian
matrices.  \Cref{sec:limit} shows that the comparison is sharp as
$k\to\infty$ and proves the convergence of $c_2(V^k/G)$ with an explicit rate;
point clouds are the closing example.

A closely related lifting framework appears in \cite{Chen2026}: an invariant
map $f$ on a reduced space is composed with finitely many linear maps that
form linear combinations of isomorphic copies, and the results are aggregated.
For $V^k$ with reduced space $V$, these elementary lifting invariants are the
maps $X\mapsto f(Xw)$ with $w\in\R^k$, the case $\ell=1$ of the substitutions
$X\mapsto XA$ of \cref{subsec:invariants}.  For finite groups,
\cite[Theorem~3]{Chen2026} shows that such a finite lift of a bilipschitz map
is bilipschitz whenever its descended map is injective, without an explicit
distortion bound; the extension to infinite compact groups is posed there as
open \cite[\S6]{Chen2026}.  The present lift uses $\ell\geq2n$ copies
and all Haar-random frames, applies to
every compact group, and controls the distortion uniformly in $k$.

\section{Bilipschitz polarization of diagonal powers}
\label{sec:polarization}

The stabilization of Noether numbers raises the metric question: is
$c_2(V^k/G)$ uniformly bounded as $k\to\infty$, and can a bilipschitz embedding
of $V^\ell/G$ be polarized to one of $V^k/G$?  Zero padding shows that
$c_2(V^k/G)$ is nondecreasing in $k$, so boundedness is the issue; we answer it
by an explicit lifting construction whose overhead is independent of $k$.

\subsection{Haar--Stiefel lifting across diagonal powers}

For a positive integer $r$, identify the orthogonal direct sum $V^r$ with
$\operatorname{Hom}(\R^r,V)$.  After choosing an orthonormal basis of $V$, an
element $X\in V^r$ is an $n\times r$ matrix, and $\norm{X}$ denotes its
Hilbert--Schmidt norm.  The group acts by left multiplication, and the quotient
metric is
\[
  D_r(X,Y)=\inf_{g\in G}\norm{gX-Y}.
\]
Compactness of $G$ implies that the infimum is attained.  The arguments below
hold verbatim for an arbitrary subgroup $G\leq \mathrm{O}(V)$ with
$D_r$ read as a
pseudometric.  Zero padding $V^\ell\hookrightarrow V^k$ ($\ell\leq k$)
appends zero columns; for every $g$ the padded difference $gX-Y$ has the same
nonzero block as the unpadded one, so padding is isometric on quotients and
\begin{equation}\label{eq:padding}
  c_2(V^\ell/G)\leq c_2(V^k/G)\qquad(\ell\leq k),
\end{equation}
by restricting any embedding of the larger quotient.

Fix integers $1\leq\ell\leq k$ and a $G$-invariant map
$\phi_\ell:V^\ell\to \mathcal{H}$ into a real Hilbert space
$\mathcal{H}$ such that
\begin{equation}\label{eq:base-map}
  \alpha_\ell D_\ell(U,U')
  \leq\norm{\phi_\ell(U)-\phi_\ell(U')}_{\mathcal{H}}
  \leq\gamma_\ell D_\ell(U,U')
\end{equation}
for all $U,U'\in V^\ell$, where $0<\alpha_\ell\leq\gamma_\ell$.  Write
$\kappa_\ell=\gamma_\ell/\alpha_\ell$.
For a linear map $T$ between finite-dimensional
inner-product spaces, let $\smin(T)=\inf_{\norm{v}=1}\norm{Tv}$, and for a
symmetric matrix $A$ let $\lmin(A)$ denote its least eigenvalue.

Define the Stiefel manifold
\[
  \St(\ell,k)=\{P\in\R^{k\times \ell}:P^{\mathsf T}P=I_\ell\},
\]
and let $\mu_{\ell,k}$ be its normalized Haar probability measure, the unique
probability measure invariant under the left action of $\mathrm{O}(k)$
\cite{James1954}; equivalently, $P$ is distributed as the first $\ell$
columns of a Haar-distributed orthogonal matrix
\cite[proof of Lemma~2.12]{Meckes2019}.  The columns of
$P$ form an orthonormal $\ell$-frame, $P^{\mathsf T}:\R^k\to\R^\ell$ is the
associated coordinate projection, and $PP^{\mathsf T}$ is the orthogonal
projector onto $\im P$.

For $1\leq s\leq k$ and an $s$-dimensional subspace $S\subseteq\R^k$, define
\begin{equation}\label{eq:h-def}
  h_{k,\ell,s}
  =\int_{\St(\ell,k)}\smin(P^{\mathsf T}|_S)^2\,d\mu_{\ell,k}(P).
\end{equation}

\begin{lemma}\label[lemma]{lem:h-basic}
  Let $S\subseteq\R^k$ be an $s$-dimensional subspace, let
  $R_S\in\R^{k\times s}$ have orthonormal columns spanning $S$, and let
  $P\in\St(\ell,k)$.
  \begin{enumerate}
    \item[(a)] The integral in \eqref{eq:h-def} does not depend on the choice of
      $S$, so $h_{k,\ell,s}$ depends only on $k,\ell,s$.
    \item[(b)] The least singular value satisfies
      \begin{equation}\label{eq:principal-angle-matrix}
        \smin(P^{\mathsf T}|_S)^2
        =\lmin(R_S^{\mathsf T}PP^{\mathsf T}R_S).
      \end{equation}
    \item[(c)] If $S\subseteq S'\subseteq\R^k$, then
      \begin{equation}\label{eq:monotone}
        \smin(P^{\mathsf T}|_S)\geq\smin(P^{\mathsf T}|_{S'}).
      \end{equation}
  \end{enumerate}
\end{lemma}

\begin{proof}
  For (a), if $Q\in \mathrm{O}(k)$, then
  $\smin(P^{\mathsf T}|_{QS})=\smin((Q^{\mathsf T}P)^{\mathsf T}|_S)$.
  The frame $Q^{\mathsf T}P$ is again Haar distributed.  Integrating proves
  independence of $S$, since $\mathrm{O}(k)$ acts transitively on $s$-planes.

  For (b), the matrix of $P^{\mathsf T}|_S$ in the frame $R_S$ is
  $P^{\mathsf T}R_S$, so
  $\smin(P^{\mathsf T}|_S)^2=\min_{\norm w=1}\norm{P^{\mathsf T}R_Sw}^2$, which
  is the least eigenvalue of $(P^{\mathsf T}R_S)^{\mathsf T}(P^{\mathsf T}R_S)
  =R_S^{\mathsf T}PP^{\mathsf T}R_S$.

  For (c), the infimum defining $\smin(P^{\mathsf T}|_S)$ runs over the unit
  sphere of $S$, a subset of the unit sphere of $S'$.
\end{proof}

The eigenvalues of $R_S^{\mathsf T}PP^{\mathsf T}R_S=(R_S^{\mathsf
T}P)(R_S^{\mathsf T}P)^{\mathsf T}$
lie in $[0,1]$, since $PP^{\mathsf T}$ is an orthogonal projector.  The
singular values of $R_S^{\mathsf T}P$ are the cosines of the principal angles
between $S$ and $\im P$, so these eigenvalues are the squared cosines of the
principal angles, together with $s-\ell$ additional zeros when $s>\ell$.
When $s\leq\ell$ and $s\leq k-\ell$, the matrix $R_S^{\mathsf
T}PP^{\mathsf T}R_S$
has a real matrix-variate beta distribution \cite[Lemma~2.12]{Meckes2019}, and
its eigenvalues form the real Jacobi ensemble
\cite[\S2.1.2]{Johnstone2008}, \cite{Muirhead1982}; the case $s=1$ is the beta
distribution of \cite{FranklMaehara1990}, and the largest principal angle
between equal-dimensional subspaces is studied in
\cite{AbsilEdelmanKoev2006}.  In general, when $s>\ell$ at least $s-\ell$ of the
eigenvalues vanish for every $P$, and when $s+\ell>k$ at least $s+\ell-k$ of
them equal one for every $P$; almost surely these bounds are attained, and the
remaining eigenvalues follow a real Jacobi distribution.

Define the \emph{Haar--Stiefel lift}
\[
  \widetilde\Phi(X)(P)=\phi_\ell(XP),
  \qquad
  \widetilde\Phi:V^k\longrightarrow
  L^2(\St(\ell,k),\mu_{\ell,k};\mathcal{H}).
\]
Since $(gX)P=g(XP)$, the map is $G$-invariant.  Thus $\widetilde\Phi$ applies
$\phi_\ell$ to the substitutions $X\mapsto XA$ of \cref{subsec:invariants},
with $A$ restricted to orthonormal frames and the results aggregated in $L^2$.
Notice that $P$ is the
integration variable in an $L^2$-valued map; the construction is deterministic.
The map $P\mapsto\phi_\ell(XP)$ is continuous, being the composition of the
linear map $P\mapsto XP$ with $\phi_\ell$, which is Lipschitz by
\eqref{eq:base-map}; since $\St(\ell,k)$ is compact its image is a compact,
hence separable and bounded, subset of $\mathcal H$, so $\widetilde\Phi(X)$ is
a well-defined element of $L^2$.

The geometric heart of the lift is a joint-support observation: a pair of
configurations, however many copies are stacked, occupies a support of
dimension at most $2n$, and this one subspace serves every group element
simultaneously.  A closely related paired-configuration argument underlies
Domokos's reduction of orbit separation by polynomial invariants to at most
$2\dim V$ copies \cite[Theorem~2]{Domokos2007}; here it is used quantitatively.

\begin{lemma}[Joint row support]\label[lemma]{lem:support}
  Let $X,Y\in V^k$, not both zero, and define the joint row support by
  \[
    S_{X,Y}=\im X^{\mathsf T}+\im Y^{\mathsf T}\subseteq\R^k,
    \qquad 1\leq s=\dim S_{X,Y}\leq 2n.
  \]
  Then for every $g\in G$ and every $P\in\St(\ell,k)$,
  \[
    \norm{(gX-Y)P}
    \geq\smin(P^{\mathsf T}|_{S_{X,Y}})\norm{gX-Y},
  \]
  and consequently
  \begin{equation}\label{eq:restricted-lower}
    D_\ell(XP,YP)
    \geq\smin(P^{\mathsf T}|_{S_{X,Y}})D_k(X,Y).
  \end{equation}
\end{lemma}

\begin{proof}
  Both $X$ and $Y$ have $n$ rows, so $s\leq2n$.  Fix $g\in G$ and set
  $\Delta=gX-Y$.
  Left multiplication by $g\in G\leq \mathrm{O}(V)$ replaces the rows of $X$ by
  linear combinations of the rows of $X$, so all rows of $\Delta$ lie in
  $S_{X,Y}$.  Write $b_1,\ldots,b_n\in\R^k$ for the transposed rows of $\Delta$;
  then $(\Delta P)^{\mathsf T}$ has columns $P^{\mathsf T}b_i$, and
  \[
    \norm{\Delta P}^2=\sum_{i=1}^n\norm{P^{\mathsf T}b_i}^2
    \geq\smin(P^{\mathsf T}|_{S_{X,Y}})^2\sum_{i=1}^n\norm{b_i}^2
    =\smin(P^{\mathsf T}|_{S_{X,Y}})^2\norm{\Delta}^2,
  \]
  which is the first inequality.  The factor $\smin(P^{\mathsf T}|_{S_{X,Y}})$
  depends on $P$ and on the pair $(X,Y)$ but not on $g$.  Since $(gX)P=g(XP)$,
  the first inequality gives, for every $g\in G$,
  \[
    \norm{g(XP)-YP}
    \geq\smin(P^{\mathsf T}|_{S_{X,Y}})\norm{gX-Y}
    \geq\smin(P^{\mathsf T}|_{S_{X,Y}})D_k(X,Y),
  \]
  and taking the infimum over $g$ on the left yields
  \eqref{eq:restricted-lower}.
\end{proof}

\begin{lemma}[Mean projector]\label[lemma]{lem:mean-projector}
  The Haar measure on $\St(\ell,k)$ satisfies
  \[
    \int_{\St(\ell,k)}PP^{\mathsf T}\,d\mu_{\ell,k}(P)=\frac{\ell}{k}I_k.
  \]
  Consequently, for every $\Delta\in\R^{n\times k}$,
  \begin{equation}\label{eq:mean-energy}
    \int_{\St(\ell,k)}\norm{\Delta
    P}^2\,d\mu_{\ell,k}(P)=\frac{\ell}{k}\norm{\Delta}^2.
  \end{equation}
\end{lemma}

\begin{proof}
  Let $\Pi$ denote the integral.  For every $Q\in \mathrm{O}(k)$ the
  frame $QP$ is again
  Haar distributed, so $\Pi=Q\Pi Q^{\mathsf T}$; since the standard action of
  $\mathrm{O}(k)$ on $\R^k$ is irreducible, the symmetric matrix
  $\Pi$ is a scalar
  multiple of $I_k$, and $\tr\Pi=\int\tr(P^{\mathsf T}P)\,d\mu_{\ell,k}=\ell$
  fixes the multiple as $\ell/k$.  For \eqref{eq:mean-energy},
  $\norm{\Delta P}^2=\tr(\Delta PP^{\mathsf T}\Delta^{\mathsf T})$ integrates to
  $\tr(\Delta\Pi\Delta^{\mathsf T})=\frac\ell k\norm\Delta^2$.
\end{proof}

\begin{theorem}\label[theorem]{thm:haar}
  Let $1\leq\ell\leq k$ with $k\geq2n$, and let
  $\phi_\ell:V^\ell\to\mathcal H$ be a $G$-invariant map into a real Hilbert
  space satisfying
  \[
    \alpha_\ell D_\ell(U,U')
    \leq\norm{\phi_\ell(U)-\phi_\ell(U')}_{\mathcal H}
    \leq\gamma_\ell D_\ell(U,U'),
    \qquad 0<\alpha_\ell\leq\gamma_\ell,
  \]
  for all $U,U'\in V^\ell$.  Write $\kappa_\ell=\gamma_\ell/\alpha_\ell$ and let
  $\widetilde\Phi(X)(P)=\phi_\ell(XP)$ be its Haar--Stiefel lift.  Recall that
  $h_{k,\ell,2n}$ is the mean of $\smin(P^{\mathsf T}|_S)^2$ over Haar frames
  $P$, for any fixed $2n$-plane $S$.  Then for all $X,Y\in V^k$,
  \begin{equation}\label{eq:haar-bounds}
    \alpha_\ell\sqrt{h_{k,\ell,2n}}D_k(X,Y)
    \leq
    \norm{\widetilde\Phi(X)-\widetilde\Phi(Y)}_{L^2}
    \leq
    \gamma_\ell\sqrt{\frac{\ell}{k}}D_k(X,Y).
  \end{equation}
  Consequently,
  \begin{equation}\label{eq:haar-overhead}
    \kappa(\widetilde\Phi)
    \leq\kappa_\ell\sqrt{\frac{\ell}{kh_{k,\ell,2n}}}
  \end{equation}
  whenever $h_{k,\ell,2n}>0$, which holds exactly when $\ell\geq2n$.
\end{theorem}

\begin{proof}
  By the definition of the lift and of the $L^2$ norm,
  \[
    \norm{\widetilde\Phi(X)-\widetilde\Phi(Y)}_{L^2}^2
    =\int_{\St(\ell,k)}\norm{\phi_\ell(XP)-\phi_\ell(YP)}_{\mathcal H}^2
    \,d\mu_{\ell,k}(P),
  \]
  and we bound this integral from below and from above.

  For the lower estimate we may assume $D_k(X,Y)>0$.  By \cref{lem:support},
  the joint support $S_{X,Y}=\im X^{\mathsf T}+\im Y^{\mathsf T}$ has
  dimension at
  most $2n$; since $k\geq2n$, extend it to a $2n$-plane $S'\supseteq S_{X,Y}$,
  and by \eqref{eq:monotone} the restricted least singular value can only
  decrease.  Combining with
  \eqref{eq:restricted-lower} and the lower inequality in \eqref{eq:base-map},
  \[
    \norm{\phi_\ell(XP)-\phi_\ell(YP)}_{\mathcal H}
    \geq\alpha_\ell D_\ell(XP,YP)
    \geq\alpha_\ell\smin(P^{\mathsf T}|_{S'})D_k(X,Y)
  \]
  for every $P$.  Squaring and integrating, with \eqref{eq:h-def} applied to
  $S'$,
  \[
    \norm{\widetilde\Phi(X)-\widetilde\Phi(Y)}_{L^2}^2
    \geq\alpha_\ell^2D_k(X,Y)^2\int_{\St(\ell,k)}\smin(P^{\mathsf T}|_{S'})^2
    \,d\mu_{\ell,k}(P)
    =\alpha_\ell^2h_{k,\ell,2n}D_k(X,Y)^2.
  \]

  For the upper estimate, fix $g\in G$ and set $\Delta=gX-Y$.  Since
  $(gX)P=g(XP)$, we have $D_\ell(XP,YP)\leq\norm{\Delta P}$ for every
  $P$, so by the upper inequality in
  \eqref{eq:base-map} and \eqref{eq:mean-energy},
  \[
    \norm{\widetilde\Phi(X)-\widetilde\Phi(Y)}_{L^2}^2
    \leq\gamma_\ell^2\int\norm{\Delta P}^2\,d\mu_{\ell,k}(P)
    =\gamma_\ell^2\frac{\ell}{k}\norm{gX-Y}^2.
  \]
  Taking the infimum over $g$ completes the proof of \eqref{eq:haar-bounds}, and
  dividing the right inequality in \eqref{eq:haar-bounds} by the left one gives
  \eqref{eq:haar-overhead}.  Finally, for $\ell<2n$
  the restriction of $P^{\mathsf T}$ to a $2n$-plane has rank at most $\ell$ and
  is singular for every $P$, so $h_{k,\ell,2n}=0$.  For $\ell\geq2n$,
  \cref{prop:dominates} below bounds $kh_{k,\ell,2n}$ from below by the
  expected squared least singular value of an $\ell\times2n$ standard Gaussian
  matrix, which is positive because such a matrix has full rank almost surely.
\end{proof}

\begin{remark}\label[remark]{rem:threshold}
  The left and right inequalities in \eqref{eq:haar-bounds} use different
  information about the compression: the upper bound uses only the
  mean of $PP^{\mathsf T}$, while the
  lower bound needs control of the worst direction of $P^{\mathsf T}$ on a fixed
  $2n$-plane, which is impossible for $\ell<2n$.  The resulting threshold
  $\ell\geq2n$ is specific to this support argument.  For example, if $G$ is
  trivial and $\phi_1=\operatorname{id}_V$, then \eqref{eq:mean-energy} gives
  \[
    \norm{\widetilde\Phi(X)-\widetilde\Phi(Y)}_{L^2}^2=\frac1k\norm{X-Y}^2,
  \]
  so the lift has distortion one with a single retained copy.
  Whether, for general representations, lifts on fewer than $2n$ copies can be
  bilipschitz with an overhead bounded independently of $k$ is open.
\end{remark}

\subsection{Comparison with the Gaussian constant}\label{subsec:comparison}

Recall from \cref{subsec:overview} that, for integers $M\geq r\geq1$,
$a_{M,r}=\E\,\smin(\Gamma_{M,r})^2$, where $\Gamma_{M,r}$ is an $M\times r$
matrix with independent $N(0,1)$ entries.  Equivalently,
$a_{M,r}=\E\,\lmin(W)$ for the real Wishart matrix
$W=\Gamma_{M,r}^{\mathsf T}\Gamma_{M,r}$, normalized so that $\E\,W=MI_r$.  For
background on Wishart distributions see \cite{Muirhead1982,Forrester2010};
Gaussian eigenvalue formulas appear in \cite{Edelman1988}, and
least-singular-value tail estimates in \cite{RudelsonVershynin2009}.

For $1\leq s\leq\ell\leq k$ and a fixed $s$-plane $S\subseteq\R^k$, the two
quantities to be compared are
\[
  h_{k,\ell,s}=\E_P\,\smin(P^{\mathsf T}|_S)^2
  \qquad\text{and}\qquad
  a_{\ell,s}=\E\,\smin(\Gamma_{\ell,s})^2,
\]
with $P$ Haar distributed on $\St(\ell,k)$.  Both $h_{k,\ell,s}$ and
$a_{\ell,s}/k$ are expected squared least singular values of a
compression $\R^k\to\R^\ell$ restricted to an $s$-plane $S$: the
first for the Haar coordinate projection $P^{\mathsf T}$, the second for the
scaled Gaussian matrix $k^{-1/2}Z^{\mathsf T}$, where $Z\in\R^{k\times\ell}$
has independent $N(0,1)$ entries.  The two compressions have the same second
moments, $\E\norm{P^{\mathsf T}u}^2=\E\norm{k^{-1/2}Z^{\mathsf T}u}^2
=(\ell/k)\norm u^2$, and the next proposition shows that the Haar compression
has at least as large an expected squared least singular value.

\begin{proposition}\label[proposition]{prop:dominates}
  For $1\leq s\leq \ell\leq k$,
  \begin{equation}\label{eq:dominates}
    h_{k,\ell,s}\geq\frac{a_{\ell,s}}{k}.
  \end{equation}
  Consequently,
  \[
    \sqrt{\frac{\ell}{kh_{k,\ell,s}}}
    \leq\sqrt{\frac{\ell}{a_{\ell,s}}}.
  \]
  In particular, for $2n\leq\ell\leq k$ the Haar--Stiefel lift satisfies
  \[
    \kappa(\widetilde\Phi)
    \leq\kappa_\ell\sqrt{\frac{\ell}{kh_{k,\ell,2n}}}
    \leq\kappa_\ell\sqrt{\frac{\ell}{a_{\ell,2n}}},
  \]
  independently of $k$.
\end{proposition}

\begin{proof}
  Fix an $s$-plane $S\subseteq\R^k$ with orthonormal frame $R_S$, and let
  $Z\in\R^{k\times\ell}$ have independent $N(0,1)$ entries.  We compute
  $\E\,\lmin(R_S^{\mathsf T}ZZ^{\mathsf T}R_S)$ in two ways.

  First, $Z^{\mathsf T}R_S$ is an $\ell\times s$ standard Gaussian matrix,
  because $R_S$ has orthonormal columns, so
  \[
    \E\,\lmin(R_S^{\mathsf T}ZZ^{\mathsf T}R_S)
    =\E\,\smin(Z^{\mathsf T}R_S)^2=a_{\ell,s}.
  \]

  Second, use the polar decomposition $Z=P(Z^{\mathsf T}Z)^{1/2}$, where
  $Z^{\mathsf T}Z$ is almost surely positive definite and
  $P=Z(Z^{\mathsf T}Z)^{-1/2}\in\St(\ell,k)$.  The frame $P$ is Haar distributed
  \cite[proof of Lemma~2.12]{Meckes2019}, and it is independent of
  $Z^{\mathsf T}Z$: for every $Q\in \mathrm{O}(k)$, the matrix $QZ$ has the same
  distribution as $Z$, the same Gram matrix $Z^{\mathsf T}Z$, and polar frame
  $QP$, so $(QP,Z^{\mathsf T}Z)$ has the same distribution as
  $(P,Z^{\mathsf T}Z)$; hence the conditional distribution of $P$ given
  $Z^{\mathsf T}Z$ is invariant under $\mathrm{O}(k)$, and so is almost surely
  the Haar measure.  Thus $P$ and $Z^{\mathsf T}Z$ are independent.
  Since $ZZ^{\mathsf T}=P(Z^{\mathsf
  T}Z)P^{\mathsf T}$, the linear map $\mathcal M_P$ on symmetric
  $\ell\times\ell$
  matrices defined by
  \[
    \mathcal M_P(A)=R_S^{\mathsf T}PAP^{\mathsf T}R_S
    \qquad\text{satisfies}\qquad
    R_S^{\mathsf T}ZZ^{\mathsf T}R_S=\mathcal M_P(Z^{\mathsf T}Z).
  \]
  For fixed $P$, the function $A\mapsto\lmin(\mathcal M_P(A))
  =\inf_{\norm v=1}v^{\mathsf T}\mathcal M_P(A)v$ is an infimum of linear
  functionals, hence concave.  We use Jensen's inequality in the form
  $\E\,\psi(W)\leq\psi(\E\,W)$ for a concave function $\psi$ of an integrable
  random symmetric matrix $W$.  Apply it conditionally on $P$ with
  $W=Z^{\mathsf T}Z$, which is independent of $P$ and has
  $\E\,Z^{\mathsf T}Z=kI_\ell$:
  \begin{align*}
    \E\bigl[\lmin(\mathcal M_P(Z^{\mathsf T}Z))\bigm|P\bigr]
    &\leq\lmin\bigl(\mathcal M_P(\E\,Z^{\mathsf T}Z)\bigr)
    =\lmin\bigl(\mathcal M_P(kI_\ell)\bigr)\\
    &=k\,\lmin(R_S^{\mathsf T}PP^{\mathsf T}R_S)
    =k\,\smin(P^{\mathsf T}|_S)^2,
  \end{align*}
  the last step by \eqref{eq:principal-angle-matrix}.  Averaging over the Haar
  frame $P$ and comparing with the first computation gives
  $a_{\ell,s}\leq kh_{k,\ell,s}$, which is \eqref{eq:dominates}.  The second
  statement follows by rearranging, and the last by inserting it into
  \eqref{eq:haar-overhead} with $s=2n$.
\end{proof}

In words, the Gaussian compression is the Haar compression followed by the
random positive factor $(Z^{\mathsf T}Z/k)^{1/2}$, whose square has mean
$I_\ell$, and this extra anisotropy can only lower the expected least
eigenvalue.  The
inequality is sharp as $k\to\infty$:
by \cref{prop:fixed-base} below, $kh_{k,\ell,s}\to a_{\ell,s}$, so
\[
  \sup_{k\geq\ell}\sqrt{\frac{\ell}{kh_{k,\ell,s}}}=\sqrt{\frac{\ell}{a_{\ell,s}}}
\]
exactly, and every estimate for the Gaussian constant transfers to the lift
without loss.

Several estimates make the bound explicit.  Gordon's comparison theorem
\cite{Gordon1985}, in the form \cite[Theorem~2.13]{DavidsonSzarek2001}
(rescaled from entry variance $1/M$ to variance one), gives
$\E\,\smin(\Gamma_{M,r})\geq\sqrt M-\sqrt r$, hence by Jensen's inequality
\begin{equation}\label{eq:gordon}
  a_{M,r}\geq\bigl(\sqrt M-\sqrt r\bigr)^2\qquad(M\geq r).
\end{equation}
This is useful away from the square case, but its
right-hand side vanishes when $M=r$.  The next estimate gives the required
positive bound in the square case.

\begin{proposition}\label[proposition]{prop:near-square}
  There is a universal constant $c>0$ such that, for all integers $r\geq1$,
  \[
    a_{r,r}\geq\frac{c}{4r},
    \qquad\text{equivalently}\qquad
    \sqrt{\frac{r}{a_{r,r}}}\leq\frac{2}{\sqrt c}\,r.
  \]
  Consequently the Haar--Stiefel lift at the threshold $\ell=2n\leq k$ satisfies
  \[
    \kappa(\widetilde\Phi)
    \leq\frac{4n}{\sqrt c}\,\kappa_{2n}.
  \]
\end{proposition}

\begin{proof}
  Rudelson and Vershynin \cite[Theorem~1.1]{RudelsonVershynin2009} prove that
  there are universal constants $C,c_0>0$ such that, for all integers $M\geq
  r\geq1$ and all $\eps\geq0$,
  \[
    \Pr\Bigl(\smin(\Gamma_{M,r})\leq\eps\bigl(\sqrt M-\sqrt{r-1}\bigr)\Bigr)
    \leq(C\eps)^{M-r+1}+e^{-c_0M}.
  \]
  Put $p_0=(1-e^{-c_0})/2$ and choose $\eps_0>0$ with $C\eps_0\leq p_0$.  Since
  $M-r+1\geq1$, $C\eps_0\leq p_0<1$, and $M\geq1$, at $\eps=\eps_0$ the right
  side is at most $p_0+e^{-c_0}=p_0+(1-2p_0)=1-p_0$.
  Hence $\smin(\Gamma_{M,r})^2>\eps_0^2(\sqrt M-\sqrt{r-1})^2$ with probability
  at least $p_0$, and
  \[
    a_{M,r}\geq c\bigl(\sqrt M-\sqrt{r-1}\bigr)^2,\qquad c=p_0\eps_0^2 .
  \]
  At $M=r$, rationalizing the difference of square roots gives
  $\bigl(\sqrt r-\sqrt{r-1}\bigr)^2=(\sqrt r+\sqrt{r-1})^{-2}\geq(4r)^{-1}$,
  which is the first statement.  The second follows from \cref{prop:dominates}
  with $\ell=r=2n$.
\end{proof}

Conversely, for $W=\Gamma_{r,r}^{\mathsf T}\Gamma_{r,r}$ the ordered
eigenvalues have density
\[
  p(\lambda)
  =C_r\exp\Bigl(-\frac12\sum_{i=1}^r\lambda_i\Bigr)
  \prod_{i=1}^r\lambda_i^{-1/2}\prod_{i<j}(\lambda_j-\lambda_i),
  \qquad 0<\lambda_1<\cdots<\lambda_r,
\]
where $C_r$ is a normalizing constant \cite[p.~545, Eq.~(1)]{Edelman1988}.
Translating every eigenvalue by $t\geq0$ leaves the differences
$\lambda_j-\lambda_i$ unchanged, multiplies the exponential factor by
$e^{-rt/2}$, and decreases the factors $\lambda_i^{-1/2}$, so
\[
  \Pr(\lmin(W)>t)\leq e^{-rt/2}
  \qquad\text{and}\qquad
  a_{r,r}=\int_0^\infty\Pr(\lmin(W)>t)\,dt\leq\frac2r.
\]
Thus the linear order in $r$ in \cref{prop:near-square} is unavoidable for
this comparison.

\begin{remark}\label[remark]{rem:other-estimates}
  Two further estimates are not needed below.  When $M>r+1$, the inverse of the
  Wishart matrix $W=\Gamma_{M,r}^{\mathsf T}\Gamma_{M,r}$ has mean
  $\E\,W^{-1}=I_r/(M-r-1)$ \cite[p.~97, Eq.~(12)]{Muirhead1982}, so, using
  $\lmin(W)\geq(\tr W^{-1})^{-1}$ and convexity of $x\mapsto1/x$,
  \[
    a_{M,r}=\E\,\lmin(W)\geq\E\frac1{\tr W^{-1}}\geq\frac1{\E\tr W^{-1}}
    =\frac{M-r-1}{r}.
  \]
  If $M,r\to\infty$ with $r/M\to\rho\in(0,1)$, then
  $\lmin(W)/M\to(1-\sqrt\rho)^2$ almost surely \cite{BaiYin1993}; the limit is
  the left edge of the Marchenko--Pastur distribution
  \cite{MarchenkoPastur1967}.  Since
  $0\leq\lmin(W)/M\leq\tr W/(Mr)$ and
  $\E\bigl(\tr W/(Mr)\bigr)^2=1+2/(Mr)\leq3$, these ratios are uniformly
  integrable, so $a_{M,r}/M\to(1-\sqrt\rho)^2$ and \eqref{eq:gordon} is
  asymptotically sharp in this regime.
\end{remark}

\section{The limit \texorpdfstring{$k\to\infty$}{k to infinity} and
asymptotic stabilization of the distortion}
\label{sec:limit}

We first show that the comparison \eqref{eq:dominates} loses nothing as
$k\to\infty$.  By \cref{lem:h-basic}(a) we may take
$S=\operatorname{span}(e_1,\ldots,e_s)$; let $B_k$ be the top $s\times\ell$
block of a Haar frame $P\in\St(\ell,k)$, so that
$h_{k,\ell,s}=\E\,\smin(B_k^{\mathsf T})^2$.  Each column of a Haar
frame is uniform on the
unit sphere of $\R^k$, so rescaling the spherical moment formula
\cite[Proposition~2.5]{Meckes2019} shows that every entry $u_{ij}$ has fourth
moment $\E u_{ij}^4=3/(k(k+2))$.

\begin{proposition}[Fixed base size]\label[proposition]{prop:fixed-base}
  Fix $\ell\geq s\geq1$.  Then
  \[
    \lim_{k\to\infty}kh_{k,\ell,s}=a_{\ell,s},
    \qquad\text{hence}\qquad
    \lim_{k\to\infty}\sqrt{\frac{\ell}{kh_{k,\ell,s}}}
    =\sqrt{\frac{\ell}{a_{\ell,s}}}.
  \]
\end{proposition}

\begin{proof}
  By orthogonal invariance, take
  $S_k=\operatorname{span}(e_1,\ldots,e_s)\subseteq\R^k$.
  Then $P^{\mathsf T}|_{S_k}$ is represented by the $\ell\times s$ matrix
  $B_k^{\mathsf T}$, and we must show that
  \[
    kh_{k,\ell,s}=\E\,\smin\bigl(\sqrt k\,B_k^{\mathsf T}\bigr)^2
    \longrightarrow
    \E\,\smin(\Gamma_{\ell,s})^2=a_{\ell,s}.
  \]
  We first prove convergence in distribution and then pass to expectations.

  If $P\in\St(\ell,k)$ is Haar, then
  \[
    \sqrt{k}\,P^{\mathsf T}|_{S_k}\Longrightarrow\Gamma_{\ell,s},
  \]
  where $\Longrightarrow$ denotes convergence in distribution; this is the
  classical Gaussian limit for fixed-size blocks of Haar orthogonal matrices, a
  special case of \cite[Theorem~1]{Jiang2006}.  The map
  $A\mapsto\smin(A)^2$ is continuous, indeed
  $\abs{\smin(A)-\smin(A')}\leq\norm{A-A'}_{\mathrm{op}}$, so by the continuous
  mapping theorem $\smin(\sqrt kB_k^{\mathsf
  T})^2\Longrightarrow\smin(\Gamma_{\ell,s})^2$.

  Convergence in distribution alone does
  not give convergence of the expectations; it suffices that the squared least
  singular values are uniformly integrable, which follows from uniformly bounded
  second moments.  Every entry $u_{ij}$ of a Haar frame has fourth moment
  $\E u_{ij}^4=3/(k(k+2))$, so by the Cauchy--Schwarz inequality
  \[
    \E\norm{\sqrt kB_k}^4
    =\E\Bigl(\sum_{i=1}^s\sum_{j=1}^\ell ku_{ij}^2\Bigr)^2
    \leq\ell s\sum_{i=1}^s\sum_{j=1}^\ell k^2\,\E u_{ij}^4
    =3(\ell s)^2\frac{k}{k+2}\leq3(\ell s)^2,
  \]
  a bound that does not depend on $k$.  Since
  $\smin(\sqrt kB_k^{\mathsf T})^2\leq\norm{\sqrt kB_k}^2$, we obtain
  \[
    \sup_{k\geq\ell}\E\bigl[\smin(\sqrt kB_k^{\mathsf T})^4\bigr]
    \leq3(\ell s)^2<\infty.
  \]
  Hence the squared least singular values are uniformly integrable, and
  $kh_{k,\ell,s}\to\E\,\smin(\Gamma_{\ell,s})^2=a_{\ell,s}$.
\end{proof}

\begin{remark}\label[remark]{rem:proportional}
  The Haar--Stiefel overhead is squeezed between two bounds that do not involve
  $k$.  By \cref{lem:mean-projector}, $\E\,B_kB_k^{\mathsf
  T}=\frac\ell kI_s$, and
  $\lmin$ is concave, so $h_{k,\ell,s}\leq\ell/k$; together with
  \cref{prop:dominates},
  \[
    1\leq\sqrt{\frac{\ell}{kh_{k,\ell,s}}}\leq\sqrt{\frac{\ell}{a_{\ell,s}}}
    \leq\frac1{1-\sqrt{s/\ell}}
    \qquad(s<\ell\leq k),
  \]
  the last step by \eqref{eq:gordon}.  For fixed $s$ the right side tends to one
  as $\ell\to\infty$, uniformly in $k\geq\ell$.  In particular, if
  $\ell/k\to\theta\in(0,1]$ as $k\to\infty$, then
  $h_{k,\ell,s}\to\theta$.  With $s=2n$, taking $\ell$ proportional to $k$
  therefore makes the multiplicative distortion overhead of the lift
  tend to one,
  and \cref{cor:rate} below gives the rate.
\end{remark}

These estimates imply asymptotic stabilization of the optimal Euclidean
distortions.

\begin{theorem}[Asymptotic stabilization]\label[theorem]{thm:stab}
  Let $V$ be an $n$-dimensional real inner-product space, let
  $G\leq\mathrm{O}(V)$ be compact, and recall that
  $a_{\ell,2n}=\E\,\smin(\Gamma_{\ell,2n})^2$ for an $\ell\times2n$ standard
  Gaussian matrix $\Gamma_{\ell,2n}$.  For all $k\geq2n$ and $\ell\geq2n$,
  \begin{equation}\label{eq:upper-transfer}
    c_2(V^k/G)\leq c_2(V^\ell/G)\sqrt{\frac{\ell}{a_{\ell,2n}}},
  \end{equation}
  and $c_2(V^\ell/G)\leq c_2(V^k/G)$ whenever $\ell\leq k$; in particular, for
  $2n\leq\ell\leq k$,
  \begin{equation}\label{eq:copy-stabilization}
    c_2(V^\ell/G)
    \leq c_2(V^k/G)
    \leq c_2(V^\ell/G)\sqrt{\frac{\ell}{a_{\ell,2n}}}.
  \end{equation}
  It follows that $c_2(V^k/G)$ increases to a finite limit, which we denote
  $C_\infty(G,V)$, and that for every $\ell\geq2n$
  \begin{equation}\label{eq:limit-comparison}
    c_2(V^\ell/G)
    \leq C_\infty(G,V)
    \leq c_2(V^\ell/G)\sqrt{\frac{\ell}{a_{\ell,2n}}}.
  \end{equation}
\end{theorem}

\begin{proof}
  The finite-distortion theorem for compact orthogonal quotients
  gives $c_2(V^\ell/G)
  <\infty$ \cite[Proposition~36 and the following
  paragraph]{BlumSmithEtAl2025}, and the monotonicity is \eqref{eq:padding}.
  For \eqref{eq:upper-transfer}, if $k\leq\ell$ the bound already follows from
  \eqref{eq:padding}, since
  $a_{\ell,2n}\leq\frac1{2n}\E\tr(\Gamma_{\ell,2n}^{\mathsf
  T}\Gamma_{\ell,2n})=\ell$
  makes the square root at least one.  So assume $k\geq\ell$ and fix $\eps>0$.
  Choose a $G$-invariant map $\phi_\ell:V^\ell\to\mathcal H$ into a real
  Hilbert space with $\kappa(\phi_\ell)\leq c_2(V^\ell/G)+\eps$; it satisfies
  \eqref{eq:base-map} with $\alpha_\ell=\coLip(\phi_\ell)$ and
  $\gamma_\ell=\Lip(\phi_\ell)$, so that $\kappa_\ell=\kappa(\phi_\ell)$.  Its
  Haar--Stiefel lift $\widetilde\Phi(X)(P)=\phi_\ell(XP)$ satisfies
  \[
    c_2(V^k/G)\leq\kappa(\widetilde\Phi)
    \leq\kappa(\phi_\ell)\sqrt{\frac{\ell}{kh_{k,\ell,2n}}}
    \leq\bigl(c_2(V^\ell/G)+\eps\bigr)\sqrt{\frac{\ell}{a_{\ell,2n}}},
  \]
  by \cref{thm:haar} and then \cref{prop:dominates}.  Letting $\eps\to0$ proves
  \eqref{eq:upper-transfer}, hence \eqref{eq:copy-stabilization}.  Taking
  $\ell=2n$ in \eqref{eq:upper-transfer} gives
  $c_2(V^k/G)\leq c_2(V^{2n}/G)\sqrt{2n/a_{2n,2n}}<\infty$ for every $k\geq2n$,
  a bound independent of $k$, so the nondecreasing sequence $c_2(V^k/G)$
  converges to a finite limit $C_\infty(G,V)$.  Letting $k\to\infty$ in
  \eqref{eq:copy-stabilization} gives \eqref{eq:limit-comparison}.
\end{proof}

\begin{corollary}[Rate of stabilization]\label[corollary]{cor:rate}
  For $\ell>2n$,
  \[
    c_2(V^\ell/G)\leq C_\infty(G,V)\leq\frac{c_2(V^\ell/G)}{1-\sqrt{2n/\ell}} .
  \]
  In particular $C_\infty(G,V)\leq2\,c_2(V^{8n}/G)$, and for $\eps>0$,
  $C_\infty(G,V)\leq(1+\eps)c_2(V^\ell/G)$ whenever
  $\ell\geq2n(1+\eps)^2/\eps^2$.  Thus the relative error is
  $O(\sqrt{n/\ell})$ as $n/\ell\to0$.
\end{corollary}

\begin{proof}
  By \eqref{eq:gordon} with $(M,r)=(\ell,2n)$,
  $\sqrt{\ell/a_{\ell,2n}}\leq(1-\sqrt{2n/\ell})^{-1}$; substituting into
  \eqref{eq:limit-comparison} yields the display.
  Taking $\ell=8n$ gives the factor $2$, and $\ell\geq2n(1+\eps)^2/\eps^2$ is
  equivalent to $\sqrt{2n/\ell}\leq\eps/(1+\eps)$, that is, to
  $(1-\sqrt{2n/\ell})^{-1}\leq1+\eps$.
\end{proof}

\begin{remark}
  \Cref{thm:stab} concerns diagonal powers of one fixed representation and one
  fixed group.  It does not apply when the acting group changes with
  $k$: for instance, the
  Euclidean distortion of clouds of $n$ points in $\R^d$ is unbounded as
  $n\to\infty$ for each fixed $d\geq3$
  \cite[Proposition~30]{BlumSmithEtAl2025}.  In the examples where
  the sequence $c_2(V^k/G)$ is known exactly, it is eventually
  constant, as the Noether
  numbers are: for the cyclic group of order $r$ acting
  on $\R^2$ by rotations, $c_2(V^k/G)=r\sin(\pi/2r)$ for every $k\geq1$
  \cite[Theorem~16]{BlumSmithEtAl2025}, and for the standard actions
  of $\mathrm{O}(r)$
  on $\R^r$ and of $\mathrm{U}(r)$ on $\mathbb C^r\cong\R^{2r}$,
  $c_2(V^k/G)=\sqrt2$ for all $k\geq2$
  \cite[Proposition~17, Remark~18]{BlumSmithEtAl2025}.  Whether eventual
  constancy holds for every compact orthogonal action is open.
\end{remark}

\begin{corollary}[Point clouds]\label[corollary]{cor:clouds}
  Let $\mathcal C_{n,d}$ denote the space of $n$-point clouds in $\R^d$, with
  points counted with multiplicity, equipped with the $2$-Wasserstein
  metric.  Then $c_2(\mathcal C_{n,d})$ is nondecreasing in $d$,
  converges to a finite limit as $d\to\infty$, and for $d\geq2n$ exceeds its
  value at $d=2n$ by at most the factor $\sqrt{2n/a_{2n,2n}}\leq4n/\sqrt c$:
  \[
    c_2(\mathcal C_{n,2n})\leq c_2(\mathcal C_{n,d})\leq c_2(\mathcal
    C_{n,2n})\sqrt{\frac{2n}{a_{2n,2n}}}
    \leq\frac{4n}{\sqrt c}\,c_2(\mathcal C_{n,2n}),
  \]
  with $c$ the universal constant of \cref{prop:near-square}.
\end{corollary}

\begin{proof}
  Let $V=\R^n$ with $S_n$ permuting coordinates.  As in \cref{subsec:clouds}, an
  $n$-point cloud in $\R^d$, written as the $n\times d$ matrix $X$ whose rows
  $x_1,\ldots,x_n$ are its points, is an element of $V^d$: its $d$ columns are
  the copies of $V$, and $S_n$ permutes their coordinates simultaneously.  For
  the empirical measures $\nu_X=\frac1n\sum_i\delta_{x_i}$,
  \[
    D_d(X,Y)=\sqrt n\,W_2(\nu_X,\nu_Y),
  \]
  and multiplying a metric by a positive constant does not change distortion, so
  $c_2(\mathcal C_{n,d})=c_2(V^d/S_n)$.  Monotonicity in $d$ is
  \eqref{eq:padding}, that is, adjoining a zero coordinate.  For $d\geq2n$,
  \cref{thm:stab} with $\ell=2n$ and $k=d$ gives the first two inequalities and
  the convergence, and \cref{prop:near-square} at $M=r=2n$ gives
  $\sqrt{2n/a_{2n,2n}}\leq4n/\sqrt c$.
\end{proof}

Thus the limiting distortion of point clouds can be approximated to any
prescribed relative accuracy from its value in a sufficiently large finite
ambient dimension.  \Cref{cor:clouds} is a comparison rather than an
absolute bound, and bounds in fixed ambient dimensions propagate in
two ways.  An
improved bound for $c_2(\mathcal C_{n,2n})$, a problem in the single ambient
dimension $2n$, propagates to every $d\geq2n$ at multiplicative cost at most
$4n/\sqrt c$.  An improved bound in ambient dimension $\ell>2n$ propagates to
every $d\geq\ell$, and to the limit, at cost at most
$(1-\sqrt{2n/\ell})^{-1}$ by \cref{cor:rate}; only this second cost tends to
one, and only as $\ell\to\infty$.

\subsection*{Acknowledgments}
The author is deeply grateful to Harm Derksen for guidance and support
throughout this work and for many valuable discussions.

\subsection*{AI Statement}
During the preparation of this work, the author used ChatGPT (OpenAI) and
Claude (Anthropic) to gather and summarize references during literature review.
All of the tools' findings were reviewed by the author before use. The author
takes full responsibility for the content of this article.

\bibliographystyle{amsalpha}
\bibliography{bibliography}

@article{AbsilEdelmanKoev2006,
  author  = {Absil, P.-A. and Edelman, Alan and Koev, Plamen},
  title   = {On the largest principal angle between random subspaces},
  journal = {Linear Algebra and its Applications},
  volume  = {414},
  year    = {2006},
  pages   = {288--294},
}

@article{BaiYin1993,
  author  = {Bai, Z. D. and Yin, Y. Q.},
  title   = {Limit of the smallest eigenvalue of a large dimensional sample covariance matrix},
  journal = {Annals of Probability},
  volume  = {21},
  year    = {1993},
  pages   = {1275--1294},
}

@misc{BlumSmithEtAl2025,
  author        = {Blum-Smith, Ben and Derksen, Harm and Mixon, Dustin G. and Qaddura, Yousef and Vose, Brantley},
  title         = {Estimating the {E}uclidean distortion of an orbit space},
  year          = {2025},
  eprint        = {2506.04425},
  eprinttype    = {arxiv},
  archiveprefix = {arXiv},
  note          = {arXiv:2506.04425},
}

@article{CahillIversonMixon2024,
  author  = {Cahill, Jameson and Iverson, Joseph W. and Mixon, Dustin G.},
  title   = {Towards a bilipschitz invariant theory},
  journal = {Applied and Computational Harmonic Analysis},
  volume  = {72},
  year    = {2024},
  pages   = {101669},
}

@book{DerksenKemper2015,
  author    = {Derksen, Harm and Kemper, Gregor},
  title     = {Computational Invariant Theory},
  edition   = {2},
  publisher = {Springer},
  year      = {2015},
}

@article{Domokos2007,
  author  = {Domokos, M{\'a}ty{\'a}s},
  title   = {Typical separating invariants},
  journal = {Transformation Groups},
  volume  = {12},
  year    = {2007},
  pages   = {49--63},
}

@article{DraismaKemperWehlau2008,
  author  = {Draisma, Jan and Kemper, Gregor and Wehlau, David L.},
  title   = {Polarization of separating invariants},
  journal = {Canadian Journal of Mathematics},
  volume  = {60},
  year    = {2008},
  pages   = {556--571},
}

@article{Edelman1988,
  author  = {Edelman, Alan},
  title   = {Eigenvalues and condition numbers of random matrices},
  journal = {SIAM Journal on Matrix Analysis and Applications},
  volume  = {9},
  year    = {1988},
  pages   = {543--560},
}

@book{Forrester2010,
  author    = {Forrester, P. J.},
  title     = {Log-Gases and Random Matrices},
  publisher = {Princeton University Press},
  year      = {2010},
}

@article{FranklMaehara1990,
  author  = {Frankl, P. and Maehara, H.},
  title   = {Some geometric applications of the beta distribution},
  journal = {Annals of the Institute of Statistical Mathematics},
  volume  = {42},
  year    = {1990},
  pages   = {463--474},
}

@article{Hilbert1890,
  author  = {Hilbert, David},
  title   = {{\"U}ber die {T}heorie der algebraischen {F}ormen},
  journal = {Mathematische Annalen},
  volume  = {36},
  year    = {1890},
  pages   = {473--534},
}

@article{Jiang2006,
  author  = {Jiang, Tiefeng},
  title   = {How many entries of a typical orthogonal matrix can be approximated by independent normals?},
  journal = {Annals of Probability},
  volume  = {34},
  year    = {2006},
  pages   = {1497--1529},
}

@article{Johnstone2008,
  author  = {Johnstone, Iain M.},
  title   = {Multivariate analysis and {J}acobi ensembles: largest eigenvalue, {T}racy--{W}idom limits and rates of convergence},
  journal = {Annals of Statistics},
  volume  = {36},
  year    = {2008},
  pages   = {2638--2716},
}

@article{MarchenkoPastur1967,
  author  = {Marchenko, V. A. and Pastur, L. A.},
  title   = {Distribution of eigenvalues for some sets of random matrices},
  journal = {Mathematics of the USSR-Sbornik},
  volume  = {1},
  year    = {1967},
  pages   = {457--483},
}

@book{Meckes2019,
  author    = {Meckes, Elizabeth S.},
  title     = {The Random Matrix Theory of the Classical Compact Groups},
  publisher = {Cambridge University Press},
  year      = {2019},
}

@book{Muirhead1982,
  author    = {Muirhead, Robb J.},
  title     = {Aspects of Multivariate Statistical Theory},
  publisher = {Wiley},
  year      = {1982},
}

@article{Noether1916,
  author  = {Noether, Emmy},
  title   = {Der {E}ndlichkeitssatz der {I}nvarianten endlicher {G}ruppen},
  journal = {Mathematische Annalen},
  volume  = {77},
  year    = {1916},
  pages   = {89--92},
}

@article{RudelsonVershynin2009,
  author  = {Rudelson, Mark and Vershynin, Roman},
  title   = {Smallest singular value of a random rectangular matrix},
  journal = {Communications on Pure and Applied Mathematics},
  volume  = {62},
  year    = {2009},
  pages   = {1707--1739},
}

@book{Villani2009,
  author    = {Villani, C{\'e}dric},
  title     = {Optimal Transport: Old and New},
  series    = {Grundlehren der mathematischen Wissenschaften},
  volume    = {338},
  publisher = {Springer},
  year      = {2009},
}

@book{Weyl1946,
  author    = {Weyl, Hermann},
  title     = {The Classical Groups: Their Invariants and Representations},
  edition   = {2},
  publisher = {Princeton University Press},
  year      = {1946},
}

@incollection{DavidsonSzarek2001,
  author    = {Davidson, Kenneth R. and Szarek, Stanislaw J.},
  title     = {Local operator theory, random matrices and {B}anach spaces},
  booktitle = {Handbook of the geometry of {B}anach spaces, Vol.~I},
  publisher = {North-Holland},
  address   = {Amsterdam},
  year      = {2001},
  pages     = {317--366},
}

@article{DymEtAl2025,
  author  = {Dym, Nadav and Wellershoff, Matthias and Tsoukanis, Efstratios and Levy, Daniel and Balan, Radu},
  title   = {Quantitative bounds for sorting-based permutation-invariant embeddings},
  journal = {IEEE Transactions on Information Theory},
  volume  = {72},
  number  = {6},
  year    = {2026},
  pages   = {4297--4311},
  note    = {arXiv:2510.22186},
  doi     = {10.1109/TIT.2026.3679460},
}

@article{Gordon1985,
  author  = {Gordon, Yehoram},
  title   = {Some inequalities for {G}aussian processes and applications},
  journal = {Israel Journal of Mathematics},
  volume  = {50},
  year    = {1985},
  pages   = {265--289},
}

@article{James1954,
  author  = {James, Alan T.},
  title   = {Normal multivariate analysis and the orthogonal group},
  journal = {Annals of Mathematical Statistics},
  volume  = {25},
  year    = {1954},
  pages   = {40--75},
}

@article{MixonQaddura2025,
  author  = {Mixon, Dustin G. and Qaddura, Yousef},
  title   = {Injectivity, stability, and positive definiteness of max filtering},
  journal = {Constructive Approximation},
  volume  = {63},
  number  = {1},
  year    = {2026},
  pages   = {67--104},
  doi     = {10.1007/s00365-025-09707-6},
  note    = {arXiv:2212.11156},
}

@misc{Chen2026,
  author       = {Chen, Guorui},
  title        = {A lifting framework for constructing group-invariant embeddings},
  year         = {2026},
  howpublished = {Preprints.org},
  doi          = {10.20944/preprints202604.0336.v1},
  note         = {Preprint, doi:10.20944/preprints202604.0336.v1},
}

@article{PeyreCuturi2019,
  author  = {Peyr{\'e}, Gabriel and Cuturi, Marco},
  title   = {Computational Optimal Transport: With Applications to Data Science},
  journal = {Foundations and Trends in Machine Learning},
  volume  = {11},
  number  = {5--6},
  pages   = {355--607},
  year    = {2019},
  doi     = {10.1561/2200000073},
}

\end{document}